\documentclass[11pt]{amsart}

\usepackage[hidelinks, bookmarksnumbered,
  pdftitle={Envelopes of splines as discrete Peano kernel estimates},
  pdfauthor={David Lutterkort}]{hyperref}
\usepackage{graphicx}

\usepackage{amsmath}
\usepackage{xspace}
\usepackage{amssymb}

\newcommand{\ensmath}[1]{\ensuremath{#1}\xspace}

\newcommand{\real}{\ensmath{\mathbb{R}}}

\newcommand{\abs}[1]{\ensmath{\left\lvert#1\right\rvert}}
\newcommand{\norm}[1]{\ensmath{\lVert{#1}\rVert}}

\newcommand{\floor}[1]{\left\lfloor{#1}\right\rfloor}
\newcommand{\ceil}[1]{\left\lceil{#1}\right\rceil}

\newcommand{\bern}[2][\berndegree]{\ensuremath{B_{#2}^{#1}}\xspace}

\numberwithin{equation}{section}

\makeatletter

\newtheorem{theorem}{Theorem}[section]
\newtheorem{lemma}[theorem]{Lemma}

\newtheorem{proposition}[theorem]{Proposition}
{\theoremstyle{definition}
  
  \newtheorem*{example}{Example}}

\newcommand{\grev}[1]{\ensmath{t^*_{#1}}}
\newcommand{\Bspline}{B-spline\xspace}
\newcommand{\Bsplines}{B-splines\xspace}
\newcommand{\Holder}{H\"{o}lder\xspace}

\def\@ve#1#2{{#2_{#1}}}
\newcommand{\ve}[2][i]{\@ve{#1}{#2}}

\newcommand{\spc}[1]{{\mathcal #1}}

\newcommand{\ubnd}[1]{\ceil{#1}}
\newcommand{\lbnd}[1]{\floor{#1}}
\newcommand{\ldiff}[2][D]{\lfloor\!\!\lfloor{#1}{#2}\rfloor\!\!\rfloor}
\newcommand{\udiff}[2][D]{\lceil\!\!\lceil{#1}{#2}\rceil\!\!\rceil}

\newcommand{\newlinop}[3]{%
  \gdef#1{\@ifnextchar[
        #2#3}
  \gdef#2[##1]{\ve[##1]#3}}

\newcommand{\disym}{D}
\newlinop{\di}{\@di}{\disym}
\newcommand{\adsym}{K}
\newlinop{\ad}{\@ad}{\adsym}
\newlinop{\sdi}{\@sdi}{{\smash[t]{\tilde{\disym}}}}
\newlinop{\sad}{\@sad}{{\smash[t]{\tilde{\adsym}}}}
\newlinop{\skap}{\@skap}{{\tilde{\kappa}}}

\makeatother

\title{Envelopes of splines as discrete Peano kernel estimates}
\author{David Lutterkort}
\email{lutter@watzmann.net}
\date{December 2026}
\subjclass[2020]{41A80; 41A15, 65D07, 65D17, 65G20}
\keywords{Peano kernel, quotient theorem, B-spline, Bernstein polynomial,
  control polygon, envelope, enclosure, subdivision}

\begin{document}

\begin{abstract}
  An envelope of a function is a pair of simple functions, in particular
  piecewise linear ones, that bound it from above and below. Peano's kernel
  theorem, in the algebraic form of Sard's quotient theorem, applies to the
  difference between a spline and its control polygon. It represents the
  difference as a sum of fixed functions, \emph{discrete Peano kernels},
  weighted by differences of the coefficients. Bounding each kernel from
  above and below by piecewise linear functions gives envelopes in place of
  a single number. The kernel estimates depend only on the basis and are
  computed once, so that enveloping an individual spline costs a few scalar
  products, and they can be computed numerically where the kernels have no
  closed form, as for four-point subdivision. For \Bsplines, the control
  polygon is the discrete counterpart of the Green's function representation
  of the spline, whose kernel is the Peano kernel of linear interpolation.
\end{abstract}

\maketitle

\section{Introduction}
\label{sec:pea:intro}

Many algorithms on splines need guaranteed bounds on a function that is
given only by its coefficients: rendering, intersection and root finding,
and optimization problems with constraints that have to hold everywhere, not
just at sample points. The control polygon is the obvious simple object to
bound against, and the literature has several sharp bounds on its distance
to the function: for Bernstein polynomials~\cite{nairn1999sharp}, for
\Bsplines~\cite{reif2000best}, and piecewise linear envelopes for
splines~\cite{lutterkort2001tight}, besides the classical results that the
control polygon converges quadratically under subdivision and knot
insertion~\cite{dahmen1986subdivision, prautzsch1994convergence},
\cite[Sec.~9.4]{lyche2026spline}. The bounds of~\cite{nairn1999sharp}
and~\cite{lutterkort2001tight} already write the error as a sum of
nonnegative functions weighted by second differences of the coefficients
and apply H\"older's inequality, and~\cite{lutterkort2001tight} also
derives envelopes from it. Reif's argument by linear precision and
positivity, found independently, covers Bernstein polynomials and
\Bsplines alike. None of them relates the representation to Peano's
kernel theorem.

Peano's kernel theorem represents an error that depends linearly on the
function and vanishes on the polynomials of degree $m$ as an integral
against the derivative of order $m+1$. Sard~\cite{sard1963linear},
Atteia~\cite{atteia1992hilbertian} and
Waldron~\cite{waldron1999refinements} derive it from an elementary
factorization, Sard's quotient theorem: if a linear map $\lambda$ vanishes
on the kernel of a surjective linear map $\di$, then $\lambda = Q\di$ for
a linear map $Q$. The quotient theorem extends Peano's theorem from errors
that vanish on polynomials to errors that vanish on the kernel of any such
$\di$. As far as we know, this theory has been used for Peano-type
theorems in approximation theory, but not for control polygons. This note
applies it there.

Section~\ref{sec:pea:classic} recalls the quotient theorem and how it gives
Peano's theorem. Section~\ref{sec:pea:factor} applies it to the difference
between a function and its control polygon, with a difference operator on
the coefficients in place of the derivative. The result is a discrete Peano
kernel representation of the control-polygon error as a finite sum in place
of Peano's integral. In Section~\ref{sec:pea:bounds}, the \Holder estimate
turns into the bounds of~\cite{nairn1999sharp} and~\cite{reif2000best}.
Section~\ref{sec:pea:envelopes} shows what the discrete setting adds:
bounding each kernel by piecewise linear functions gives envelopes that are
themselves piecewise linear, from estimates that are computed once per
basis. Section~\ref{sec:pea:limit} observes that for \Bsplines the control
polygon is the discrete counterpart of the Green's function representation
of the spline, and that the Green's function is the Peano kernel of linear
interpolation. The factorization and the bounds of
Sections~\ref{sec:pea:bounds} and~\ref{sec:pea:envelopes} are those of the
author's earlier papers~\cite{nairn1999sharp, lutterkort2001tight} and
thesis~\cite{lutterkort2000envelopes}, where they were found without
reference to Peano kernels. With the recipe and the main cases
collected in Section~\ref{sec:pea:envelopes}, the note also serves
as a practical guide to constructing envelopes.

\section{Peano's kernel theorem and Sard's quotient theorem}
\label{sec:pea:classic}

Let $\lambda$ be a linear functional on $C^{m+1}[\alpha,\beta]$ that
vanishes on the polynomials $\Pi_m$ of degree at most $m$ and is built
from values and integrals of $f, f', \dots, f^{(m)}$, such as the error
of an interpolation or quadrature formula. Then Peano's
theorem~\cite{peano1913resto}, \cite[Ch.~III]{davis1963interpolation},
\cite[Thm.~1:43]{sard1963linear} asserts that
\begin{equation}
  \label{eq:pea:peano}
  \lambda f = \int_\alpha^\beta k(t) \, f^{(m+1)}(t) \, dt, \qquad
  k(t) = \frac{1}{m!} \, \lambda\bigl((\cdot-t)_+^m\bigr).
\end{equation}
The function $k$ is the \emph{Peano kernel} of $\lambda$.
Waldron~\cite{waldron1999refinements} classifies the kernels of more
general functionals, which can be measures rather than functions. Two
consequences
of~\eqref{eq:pea:peano} are the error estimates
\begin{gather}
  \label{eq:pea:hoelder}
  \abs{\lambda f} \leq \norm{k}_p \, \norm{f^{(m+1)}}_q, \qquad 1/p+1/q=1,
  \intertext{and if $k$ does not change sign}
  \label{eq:pea:mean}
  \lambda f = f^{(m+1)}(\xi) \int_\alpha^\beta k(t)\,dt
  \quad \text{for some } \xi\in[\alpha,\beta].
\end{gather}
In the second case, $\int k = \lambda\bigl(x^{m+1}/(m+1)!\bigr)$, since
$x^{m+1}/(m+1)!$ has the constant $(m+1)$st derivative $1$. The most
familiar Peano kernels are the \Bsplines themselves: for the divided
difference $\lambda f = [t_0,\dots,t_{m+1}]f$, which vanishes on $\Pi_m$,
the kernel $k$ is the \Bspline of degree $m$ with knots
$t_0,\dots,t_{m+1}$, normalized to the integral
$1/(m+1)!$~\cite{curry1966polya}. Below, \Bsplines appear in the other
role, as the functions whose error is estimated.

\begin{example}
  Let $L$ be linear interpolation at $0$ and $1$, $Lf(x) = (1-x)f(0) +
  xf(1)$, and fix $c\in[0,1]$. The error $\lambda f = (f-Lf)(c)$ vanishes
  on $\Pi_1$, so $m=1$, and~\eqref{eq:pea:peano} applies $\lambda$ to
  the truncated power $(x-t)_+$. For $t\in[0,1]$ this function vanishes
  at $x=0$ and equals $1-t$ at $x=1$, so
  \begin{equation*}
    k(t) = (c-t)_+ - c\,(1-t) = -\min(c,t)\,\bigl(1-\max(c,t)\bigr).
  \end{equation*}
  As a function of $t$, $k$ is a tent that hangs below the axis: it
  vanishes at $0$ and $1$, is linear on $[0,c]$ and on $[c,1]$, and has
  its lowest point $-c(1-c)$ at $t = c$. Since $k\leq 0$,
  \eqref{eq:pea:mean} applies with $\int_0^1 k = \lambda(x^2/2) =
  -\frac{1}{2}c(1-c)$ and gives the classical error of linear
  interpolation, $f(c)-Lf(c) = -\frac{1}{2}c(1-c)\,f''(\xi)$.

  The truncated power is not the only function that produces this
  kernel. What matters is that its second derivative in $x$ is the point
  mass at $t$; any other function with this property differs from it by
  a linear function, which $\lambda$ annihilates. The symmetric choice is
  $\frac{1}{2}\abs{x-t}$, the fundamental solution of $d^2/dx^2$, and
  indeed $(x-t)_+ - \frac{1}{2}\abs{x-t} = \frac{1}{2}(x-t)$. So
  \begin{equation*}
    k(t) = \lambda\bigl(\tfrac{1}{2}\abs{\cdot-t}\bigr).
  \end{equation*}
  This is the form that returns in the discrete setting: there,
  $\frac{1}{2}\abs{\cdot-t}$ is replaced by the spline whose control
  polygon is $\frac{1}{2}\abs{\cdot-\grev{i}}$
  (Sections~\ref{sec:pea:factor} and~\ref{sec:pea:limit}).
\end{example}

The algebraic core of Peano's theorem is the following factorization,
Sard's quotient theorem~\cite{sard1948integral},
\cite[Thm.~8:20]{sard1963linear}; see also
Atteia~\cite{atteia1992hilbertian} and
Waldron~\cite[Thm.~2.4]{waldron1999refinements}. We state it with a right
inverse $\ad$ of $\di$, the form in which it is used below.

\begin{lemma}
  \label{lem:pea:factor}
  Let $\spc{B}$, $\spc{Y}$, $\spc{U}$ be vector spaces and $\di : \spc{B}
  \to \spc{Y}$, $\ad : \spc{Y} \to \spc{B}$ and $\lambda : \spc{B} \to
  \spc{U}$ be linear maps with
  \begin{equation*}
    \di\ad = \mathrm{id}_{\spc{Y}} \qquad \text{and} \qquad
    \ker \di \subseteq \ker \lambda.
  \end{equation*}
  Then $\lambda = (\lambda\ad)\,\di$.
\end{lemma}
\begin{proof}
  For $b \in \spc{B}$, $\di(b - \ad\di b) = \di b - \di b = 0$. Therefore
  $b - \ad\di b \in \ker\di \subseteq \ker\lambda$, i.e., $\lambda b =
  \lambda\ad\di b$.
\end{proof}

The factor $\lambda\ad$ is the quotient of $\lambda$ by $\di$ that gives
the theorem its name. If $\spc{Y}$ and $\spc{U}$ are normed and
$\lambda\ad$ is bounded, then $\norm{\lambda b} \leq
\norm{\lambda\ad}\,\norm{\di b}$, the abstract form
of~\eqref{eq:pea:hoelder}~\cite[\S8:25]{sard1963linear}, and the estimate
is sharp because $\di$ is onto.

Peano's theorem is the special case $\spc{B} = C^{m+1}[\alpha,\beta]$,
$\spc{Y} = C[\alpha,\beta]$, $\spc{U} = \real$ and $\di f = f^{(m+1)}$,
with $\ker \di = \Pi_m \subseteq \ker\lambda$. Taylor's formula gives the
right inverse
\begin{equation*}
  (\ad g)(x) = \int_\alpha^\beta \frac{(x-t)_+^m}{m!} \, g(t) \, dt,
\end{equation*}
and by the lemma, $\lambda f = \lambda\ad f^{(m+1)}$. Moving $\lambda$
inside the integral gives~\eqref{eq:pea:peano}, so the Peano kernel is
$\lambda$ applied to the integral kernel $(x-t)_+^m/m!$ of $\ad$.
Waldron~\cite[Sec.~2]{waldron1999refinements} avoids this interchange: if
$\lambda$ is continuous on a suitable space, then $\lambda\ad$ is
represented by integration against a kernel, or more generally a measure.
In Section~\ref{sec:pea:factor}, the integral becomes a sum over the
differences, and the interchange is automatic.

\section{Discrete Peano kernels}
\label{sec:pea:factor}

We now apply the quotient theorem to functions given by their coefficients
in a basis, with differences of the coefficients taking the role of the
derivative. Sard already allows a difference operator in place of the
derivative, but one that acts on function values, not on
coefficients~\cite[p.~7, \S8:59]{sard1963linear}. Let $\spc{B}$ be the
space of all functions $b = \sum_j \ve[j]b B_j$ with real
coefficients. The basis functions $B_j$ have bounded support, every point
lies in the supports of finitely many of them, and the coefficients are
determined by $b$. Let $\spc{H}$ be a vector space of simpler
functions, let $\spc{U} = \spc{B} + \spc{H}$ and $\spc{W} =
\spc{B}\cap\spc{H}$, and let $L : \spc{B} \to \spc{H}$ be a linear
\emph{simplification}. The error is the linear map
\begin{equation*}
  \lambda : \spc{B} \to \spc{U}, \qquad \lambda b = b - Lb.
\end{equation*}
From here on, $\lambda$ denotes this map. Its values are functions, not
numbers as in Section~\ref{sec:pea:classic}; for a fixed point $x$, $b
\mapsto \lambda b(x)$ is a linear functional, the error at $x$.
If $\lambda b = 0$, then $b = Lb \in
\spc{H}$, so $\ker\lambda \subseteq \spc{W}$, with equality when $L$
reproduces $\spc{W}$, as it does in all examples below.

\begin{example}[Bernstein polynomials]
  For polynomials $b = \sum_{j=0}^d \ve[j]b \bern{j}$ of degree $d$ on
  $[0,1]$ in Bernstein form, $\spc{H}$ consists of the piecewise linear
  functions with breaks at the Greville abscissae $j/d$, $Lb$ is the
  control polygon, the piecewise linear interpolant of the $\ve[j]b$ at
  the $j/d$, and $\spc{W}$ consists of the linear functions, which the
  control polygon reproduces.
\end{example}

The role of the derivative in Peano's theorem is taken by a
\emph{difference operator} $\di : \spc{B} \to \real^I$, for a finite or
countable index set $I$ (in one variable, consecutive integers), whose kernel
consists of functions that $L$ reproduces, and the role of Taylor's
formula by an \emph{antidifference} $\ad : \real^I \to \spc{B}$ with
$\di\ad = \mathrm{id}$. We write $\ad[i] = \ad e_i$ for the canonical unit
vectors $e_i$. Lemma~\ref{lem:pea:factor} with $\spc{Y} = \real^I$ and
this $\lambda$ gives:

\begin{proposition}
  \label{prop:pea:bastrans}
  Let $\di : \spc{B} \to \real^I$ and $\ad : \real^I \to \spc{B}$ be
  linear with $\di\ad = \mathrm{id}$ and $\ker\di \subseteq \ker\lambda$. Then
  \begin{equation}
    \label{eq:pea:bastrans}
    \lambda b = \lambda\ad\,\di b \qquad \text{for all } b\in\spc{B}.
  \end{equation}
\end{proposition}

This is~\cite[Thm.~1]{lutterkort2000envelopes}, which assumes that $L$
reproduces $\spc{W}$ and that $\ker\di = \spc{W}$, and proves the identity
by extending $\di$ to $\spc{U}$; none of this is needed. If $\ker\di
\subsetneq \ker\lambda$, the functions $\lambda\ad[i]$ span $\lambda\spc{B}$
without being a basis.

Evaluated at a point $x$, \eqref{eq:pea:bastrans} becomes a \emph{discrete
Peano kernel} representation: the integral becomes a sum over the
differences, the derivative $f^{(m+1)}$ becomes the vector $\di b$, and
the kernel becomes the vector $\kappa(x)$ with entries $\ve[i]\kappa(x) =
\lambda\ad[i](x)$,
\begin{equation}
  \label{eq:pea:discrete}
  \lambda b(x) = \kappa(x)^T \, \di b = \sum_{i\in I} \ve[i]\kappa(x) \, \di[i]b.
\end{equation}

\begin{example}[\Bsplines]
  For a spline $b = \sum_j \ve[j]b N_j$ of degree $d \geq 2$ with interior
  knots of multiplicity at most $d$ and Greville abscissae $\grev{j}$, let $Lb$ be the control polygon, the piecewise
  linear interpolant of the $\ve[j]b$ at the $\grev{j}$, and let
  $\ve[i]{b'}$ be the coefficients of the derivative $b'$, which are the
  slopes of $Lb$. The second differences $\di[i]b = \ve[i+1]{b'} -
  \ve[i]{b'}$, the jumps in slope of $Lb$ at the interior Greville
  abscissae $\grev{i}$, annihilate exactly the linear functions. On a
  finite knot sequence, the antidifferences
  \begin{equation*}
    \ad[i] = \sum_j \tfrac{1}{2}\abs{\grev{j} - \grev{i}} \, N_j
  \end{equation*}
  are the splines whose control polygon is $\frac{1}{2}\abs{\cdot -
  \grev{i}}$, the fundamental solution of $d^2/dx^2$ at $\grev{i}$, as in
  the example of Section~\ref{sec:pea:classic}. A spline coincides with
  its control polygon wherever the $d+1$ coefficients that determine it
  lie on a line, so the kernel $\ve[i]\kappa = \lambda\ad[i]$ vanishes
  outside $(t_{i+1}, t_{i+d})$~\cite[Sec.~3.2]{lutterkort2000envelopes}.
  The Bernstein polynomials are the case of a single interval with
  $(d+1)$-fold end knots, with $\grev{j} = j/d$ and $\di[i]b =
  d\,(\ve[i+1]b - 2\ve[i]b + \ve[i-1]b)$.
\end{example}

The discrete representation needs none of the hypotheses of Peano's
theorem. There is no continuity condition, since
Lemma~\ref{lem:pea:factor} is pure algebra. The space $\spc{B}$ need not
contain the truncated powers $(\cdot-t)_+^m$, to which the classical
kernel~\eqref{eq:pea:peano} applies $\lambda$: $L$ is only defined on
$\spc{B}$. This is why the representation also covers subdivision schemes
such as the four-point scheme~\cite{dubuc1986interpolation,
dyn1987fourpoint}, whose spaces of limit functions contain no truncated
powers and whose kernels have no closed form
(Section~\ref{sec:pea:envelopes}).

On an infinite index set, two points need care. First, $\ad$ must be defined
on all of $\real^I$. On a bi-infinite knot sequence, the symmetric
antidifferences above do not achieve this, since $\sum_i
\ve[i]y\,\frac{1}{2} \abs{\grev{j}-\grev{i}}$ diverges for $y =
(1,1,\dots)$, but one-sided ones do, with control polygons $(\cdot -
\grev{i})_+$ for $i > i_0$ and $(\grev{i} - \cdot)_+$ for $i \leq i_0$; they
give the same kernels $\ve[i]\kappa$. Second, \eqref{eq:pea:discrete} moves
$\lambda$ inside a sum over $I$. This is automatic, because each coefficient
of $\ad y$ is then a finite sum and $\lambda b(x)$ depends on finitely many
coefficients.

\section{The Peano estimates}
\label{sec:pea:bounds}

With~\eqref{eq:pea:discrete}, the estimate~\eqref{eq:pea:hoelder} has a
direct discrete counterpart, H\"older's inequality for the sum:

\begin{theorem}[{\cite[Thm.~3]{lutterkort2000envelopes}}]
  \label{thm:pea:holder}
  For $1/p + 1/q = 1$, all $b\in\spc{B}$ and all~$x$,
  \begin{equation*}
    \label{eq:pea:holderframework}
    \tag{H}
    \abs{\lambda b(x)} \leq \norm{\kappa(x)}_p \, \norm{\di b}_q.
  \end{equation*}
\end{theorem}

For $p=1$ and a kernel that does not change sign, say $\kappa \geq 0$,
the norm is
\begin{equation*}
  \norm{\kappa(x)}_1 = \sum_i \lambda\ad[i](x) = \lambda z(x), \qquad
  z = \ad\,(1,1,\dots),
\end{equation*}
the error of a function all of whose differences are $1$; it plays the
role of $x^{m+1}/(m+1)!$ in~\eqref{eq:pea:mean}. For \Bsplines, the kernel
has one sign: the control polygon $\frac{1}{2}\abs{\cdot - \grev{i}}$ of
$\ad[i]$ is convex, so $\ad[i]$ is convex and lies above it,
$\ve[i]\kappa \geq 0$.

The analogy becomes exact with scaled differences. For interior knots of
multiplicity at most $d-1$, let
\begin{equation*}
  \sdi[i]b = s_i\,\di[i]b, \qquad s_i = \frac{d-1}{t_{i+d}-t_{i+1}},
\end{equation*}
be the \Bspline coefficients of $b''$. The antidifferences and kernels that
belong to $\sdi$ are $\sad[i] = \ad[i]/s_i$ and $\skap[i] =
\ve[i]\kappa/s_i$. The scaling leaves~\eqref{eq:pea:discrete} and the
bound~\eqref{eq:pea:rsbound} of Section~\ref{sec:pea:envelopes}
unchanged~\cite[Sec.~2.4]{lutterkort2000envelopes}, but unless all $s_i$
are equal it changes~\eqref{eq:pea:holderframework}. Now $\tilde{z} =
\sad\,(1,1,\dots)$ has $\tilde{z}'' = 1$, so $\tilde{z}$ is $x^2/2$ up to
an affine function, which $\lambda$
annihilates~\cite[Cor.~9]{lutterkort2000envelopes},
and~\eqref{eq:pea:holderframework} for $\sdi$ with $p=1$ reads
\begin{equation*}
  \abs{b - Lb} \leq \lambda\bigl(x^2/2\bigr)\,\max_i \abs{\sdi[i]b}.
\end{equation*}
This is Reif's bound~\cite[Thm.~5.1]{reif2000best}. His proof does not use
kernels. He first shows that $\lambda b \geq 0$ if all second differences of
$b$ are nonnegative, and then applies this to the two splines $M x^2/2 \pm
b$ with $M = \max_i \abs{\sdi[i]b}$. By~\eqref{eq:pea:discrete}, the first
step is equivalent to $\ve[i]\kappa \geq 0$ for all $i$. For quadratic $b$,
the bound is an equality, since then all $\sdi[i]b$ have the same value
$b''$.

For Bernstein polynomials of degree $d$, the coefficients of $b''$ are
$d(d-1)\,\Delta^2\ve[i]b$, with $\Delta^2\ve[i]b = \ve[i+2]b - 2\ve[i+1]b +
\ve[i]b$, and $x^2/2$ has the coefficients $j(j-1)/(2d(d-1))$, so at the
Greville abscissa $k/d$
\begin{equation*}
  \lambda\bigl(x^2/2\bigr)(k/d) = \frac{k^2}{2d^2} - \frac{k(k-1)}{2d(d-1)}
  = \frac{k(d-k)}{2d^2(d-1)}.
\end{equation*}
Between consecutive Greville abscissae $\lambda(x^2/2)$ is convex, so its
maximum is attained at one of them, at $k = \floor{d/2}$, and Reif's bound
becomes
\begin{equation*}
  \abs{b - Lb} \leq \frac{\floor{d/2}\ceil{d/2}}{2d}
  \max_i \abs{\Delta^2 \ve[i]b},
\end{equation*}
the bound of Nairn, Peters and Lutterkort~\cite[Thm.~3.1]{nairn1999sharp},
as Reif notes~\cite[Thm.~2.2]{reif2000best}. This is also how they prove
it: their second antidifferences are the kernels
$d(d-1)\,\skap[i]$~\cite[Sec.~3]{nairn1999sharp}.
Under midpoint subdivision, the second differences shrink by at least a
factor of $4$, and so does the bound.

\section{Constructive envelopes}
\label{sec:pea:envelopes}

A Peano estimate bounds the error by a number, but when working with
functions, bounds that are themselves functions are more useful: a lower and
an upper envelope that are as simple as the control polygon. The discrete
representation~\eqref{eq:pea:discrete} gives such envelopes directly.
Instead of a norm of the kernel, one bounds each kernel $\ve[i]\kappa$ from
below and above by functions in $\spc{H}$, and splits the differences by
sign. For a vector $v$, let $\ldiff[]{v}$ and $\udiff[]{v}$ be the vectors
obtained from $v$ by replacing all positive, respectively negative, entries
by $0$.

\begin{theorem}[{\cite[Thm.~2]{lutterkort2000envelopes}}]
  \label{thm:pea:rsbound}
  Let $I$ be finite, and let $\lbnd{\ad}, \ubnd{\ad} : \real^I \to \spc{H}$
  be linear maps with $\lbnd{\ad} e_i \leq \ve[i]\kappa \leq \ubnd{\ad} e_i$
  for all $i$. Then for all $b\in\spc{B}$
  \begin{equation*}
    \label{eq:pea:rsbound}
    \tag{M}
    Lb + \lbnd{\ad}\udiff{b} + \ubnd{\ad}\ldiff{b} \;\leq\; b \;\leq\;
    Lb + \lbnd{\ad}\ldiff{b} + \ubnd{\ad}\udiff{b}.
  \end{equation*}
\end{theorem}
\begin{proof}
  In~\eqref{eq:pea:discrete}, the term $\ve[i]\kappa\,\di[i]b$ is at
  least $(\lbnd{\ad}e_i)\,\di[i]b$ if $\di[i]b \geq 0$ and at least
  $(\ubnd{\ad}e_i)\,\di[i]b$ otherwise; the upper bound is
  symmetric.
\end{proof}

The theorem and its proof carry over to infinite $I$ if only finitely many
of the estimates $\lbnd{\ad} e_i$ and $\ubnd{\ad} e_i$ are nonzero at each
point, and $\lbnd{\ad} y$ and $\ubnd{\ad} y$ are defined as the sums $\sum_i
\ve[i]y\,\lbnd{\ad} e_i$ and $\sum_i \ve[i]y\,\ubnd{\ad} e_i$.

The bound~\eqref{eq:pea:rsbound} is the constructive counterpart of
\eqref{eq:pea:mean}, the mean value form. For kernels
$\ve[i]\kappa \geq 0$, the discrete mean value form bounds $\lambda b(x)$ by
$\min_i \di[i]b$ and $\max_i \di[i]b$ times $\sum_i \ve[i]\kappa(x)$.
The bound~\eqref{eq:pea:rsbound} instead weights each difference with its
own kernel estimate, needs no sign condition, and gives envelopes in
$\spc{H}$: for the control polygon, they are piecewise linear with the
same breaks as $Lb$.

\subsection*{The recipe}
Put together, the construction has four steps that are done once per
basis~\cite[Ch.~2]{lutterkort2000envelopes}:
\begin{enumerate}
\item choose the space $\spc{H}$ of simple functions and the
  simplification $L$, which fixes the error $\lambda b = b - Lb$;
\item choose a difference operator $\di$ on the coefficients, onto
  $\real^I$, with
  $\ker\di \subseteq \ker\lambda$;
\item solve $\di\ad = \mathrm{id}$ for the antidifferences $\ad[i]$, which
  gives the kernels $\ve[i]\kappa = \lambda\ad[i]$;
\item estimate the kernels by functions $\lbnd{\ad}e_i \leq \ve[i]\kappa
  \leq \ubnd{\ad}e_i$ in $\spc{H}$, and tabulate the estimates.
\end{enumerate}
For each function $b$, one then computes $\di b$, splits it by sign, and
evaluates~\eqref{eq:pea:rsbound}. The rest of this section goes through
the main cases.

\subsection*{Precomputation}
\begin{figure}
  \centering
  \includegraphics[width=\textwidth]{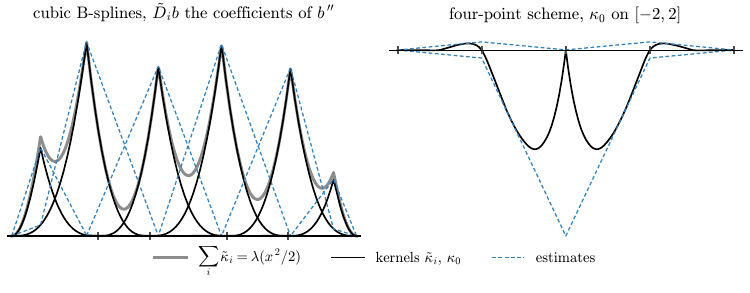}
  \caption{Discrete Peano kernels and their piecewise linear estimates.
    Left: the scaled kernels $\protect\skap[i]$ of Section~\ref{sec:pea:bounds}
    for the cubic \Bsplines of Figure~\ref{fig:pea:envelope} (ticks:
    interior knots), their upper estimates of~\cite[Thm.~5]{lutterkort2000envelopes} (dashed; the lower
    estimate is $0$) and their sum $\lambda(x^2/2)$; compare~\cite[Fig.~3]{nairn1999sharp}
    for Bernstein polynomials. Right: the kernel $\kappa_0$ of the
    four-point scheme, computed at the dyadic points of level $8$, with the
    estimates of~\cite[Table~3.1]{lutterkort2000envelopes}.}
  \label{fig:pea:kernels}
\end{figure}

The estimates $\lbnd{\ad}$ and $\ubnd{\ad}$ depend only on the basis, not
on $b$. They are computed once and tabulated; for an
individual $b$, the envelopes need only the differences $\di b$ and a few
scalar products. For \Bsplines with $(d+1)$-fold end knots, $\ad[i]$ is convex and $L\ad[i]$ is
linear between consecutive Greville abscissae, so the kernel
$\ve[i]\kappa$ is nonnegative and convex there. One can therefore take
$\lbnd{\ad} = 0$ and for $\ubnd{\ad}e_i$ the piecewise linear
interpolant of $\ve[i]\kappa$ at the
Greville abscissae~\cite[Thm.~5]{lutterkort2000envelopes}
(Figure~\ref{fig:pea:kernels}, left). The values
$\ve[i]\kappa(\grev{k})$ depend only on the degree and the knots, and are
nonzero only for $\grev{k} \in (t_{i+1}, t_{i+d})$, so each breakpoint of
the envelope costs one second difference and a scalar product with at
most $d-1$ terms. This gives the envelopes of~\cite{lutterkort2001tight}.

One of the two envelopes touches $b$ at each Greville abscissa $\grev{k}$ where the
differences $\di[i]b$ with $\grev{k} \in (t_{i+1}, t_{i+d})$ have one
sign, for instance where the control polygon of the polynomial piece is
convex, and so, for quadratic splines, at every Greville
abscissa~\cite[Sec.~3.2.2]{lutterkort2000envelopes}. With end knots of
lower multiplicity, some Greville abscissae near the ends can lie outside
the domain of the spline; the estimates then use the domain ends as
breakpoints in their place.

\subsection*{Refinement}
Refining $b$ by knot insertion or subdivision narrows the envelopes.
By~\eqref{eq:pea:rsbound}, their width is
\begin{equation*}
  \sum_i \bigl(\ubnd{\ad}e_i - \lbnd{\ad}e_i\bigr)\,\abs{\di[i]b}.
\end{equation*}
Refinement acts differently on the two factors. Take the scaled
differences $\sdi[i]b$ of Section~\ref{sec:pea:bounds}, the \Bspline
coefficients of $b''$, and their kernels $\skap[i]$, which give the same
envelopes. The differences stay bounded: knot insertion replaces the
coefficients of $b''$ by convex combinations of them. The kernels, on the
other hand, shrink with the knot spacing. This is how
Peano's theorem behaves on a short interval: $f^{(m+1)}$ stays the same,
and the kernel shrinks with the length of the interval.

For Bernstein polynomials, midpoint subdivision shrinks the kernels
$\skap[i]$ by exactly a factor of $4$. Each half carries the Bernstein basis of $[0,1]$,
dilated by $h = 1/2$ (and translated, for the right half). Since $\sdi$
takes second derivatives, the antidifferences, the kernels and their
estimates are those of $[0,1]$, dilated and multiplied by $h^2 = 1/4$,
while the differences are convex combinations of the old ones. So the
width is at most $\max_i\abs{\sdi[i]b}$ times $\max_x \sum_i
(\ubnd{\sad}e_i - \lbnd{\sad}e_i)(x)$, and this bound shrinks by at least a
factor of $4$ per subdivision, like the bound of
Section~\ref{sec:pea:bounds}.

\begin{figure}
  \centering
  \includegraphics[width=\textwidth]{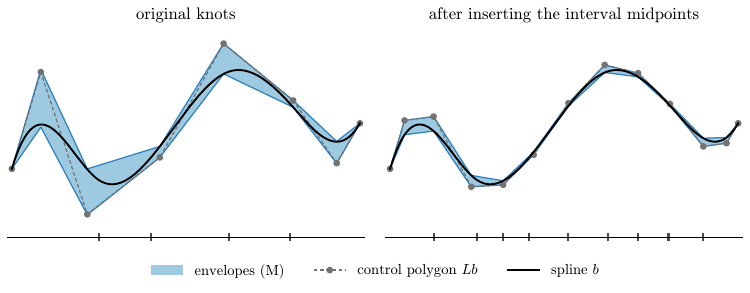}
  \caption{A cubic spline $b$ on nonuniform knots (ticks), its control
    polygon $Lb$ and the envelopes~\eqref{eq:pea:rsbound} with the
    estimates of~\cite[Thm.~5]{lutterkort2000envelopes}. Right: the same
    spline after inserting a knot at the midpoint of every knot
    interval.}
  \label{fig:pea:envelope}
\end{figure}

For nonuniform \Bsplines the kernels are not exact dilations, but the
estimates of the precomputation above give a direct bound: there
$\lbnd{\sad} = 0$, and $\sum_i \ubnd{\sad}e_i$ is the interpolant of
$\lambda(x^2/2)$ at the Greville abscissae, whose values on
$[\grev{k-1},\grev{k}]$ are at most
$(t_{k+d}-t_k)^2/(8(d-1))$~\cite[Sec.~5.1]{reif2000best}. So the width
there is at most this times $\max_i\abs{\sdi[i]b}$, quadratic in the knot
spacing.
Figure~\ref{fig:pea:envelope} shows an example: one refinement step
shrinks the maximal width of the envelopes of a cubic spline by a factor
of about $4$.

Refining until the envelopes are narrow enough, \emph{subdivide and
bound}, is the basic loop of algorithms that use them.

\subsection*{Kernels without a closed form}
For the four-point scheme~\cite{dubuc1986interpolation, dyn1987fourpoint},
$\spc{B}$ is spanned by shifts of a fundamental function that has no
closed form and no convex hull property. With second differences of the
coefficients, $L$ the interpolating polygon and the index set $I =
\mathbb{Z}$, the kernel $\kappa_0$ is supported on $[-2,2]$, but it is
only known through its values at the dyadic points, which the scheme
generates. There it takes values between about $-0.068$ and $0.005$, so
it changes sign (Figure~\ref{fig:pea:kernels}, right). The
thesis~\cite[Sec.~3.7.1]{lutterkort2000envelopes} computes piecewise linear
estimates $\lbnd{\ad}$, $\ubnd{\ad}$ with breaks at the integers by a
fixed-point iteration based on subdivide and bound, and tabulates them. This
is an example where Peano's theorem gives no formula and no sign, and the
bound~\eqref{eq:pea:rsbound} still applies.

The simplification need not be piecewise linear. With $\spc{H}$ the $C^1$
cubic splines with double knots at the integers, $\spc{W}$ consists of the
cubic polynomials, $\di$ can be taken as fourth differences of the
coefficients, and $L$ as the $C^1$ cubic Hermite interpolant at the
integers. The kernel $\kappa_0$ for this choice of $L$ and $\di$ vanishes
outside $[-1,1]$. It plays the role of the classical Peano kernel of cubic
Hermite interpolation, for which $m = 3$. The
thesis~\cite[Sec.~3.7.2]{lutterkort2000envelopes} computes estimates
$\lbnd{\ad}$, $\ubnd{\ad}$ that are themselves cubic splines, by
constructing splines above and below a piecewise linear envelope of
$\kappa_0$ and refining their constraints
symbolically~\cite[Ch.~5]{lutterkort2000envelopes}, so that~\eqref{eq:pea:rsbound}
envelops a four-point function by two $C^1$ cubic splines.

\subsection*{Curves and surfaces}
For a parametric curve, each coordinate is a function and is enveloped
separately. At each Greville abscissa this gives an axis-aligned box
around the control point, and since the envelopes are linear between
consecutive Greville abscissae, the curve lies there in the convex hull of
the two boxes~\cite[Sec.~3.8]{lutterkort2000envelopes}. For
tensor-product polynomials and B\'ezier triangles, $\spc{H}$ consists of
the piecewise bilinear or piecewise linear functions over the control net,
and $\di$ can be chosen in several ways (Section~\ref{sec:pea:outlook}).
Convexity of the antidifferences no longer gives good enough estimates, and the
thesis computes them by subdivide and bound, as for the four-point
scheme~\cite[Ch.~4]{lutterkort2000envelopes}.

\subsection*{Choice of estimates}
Theorem~\ref{thm:pea:rsbound} holds for any pointwise estimates of the
kernels, so choosing them is a separate design decision. The estimates for
\Bsplines above interpolate the kernels at the Greville abscissae; for
Bernstein polynomials, both estimates, $0$ and the interpolant, are exact at
the ends of the interval, where the kernels vanish. The \emph{subdividable
linear efficient function enclosures} (slefes) analyzed by Peters and
Wu~\cite{peters2002optimality}, which go back
to~\cite{lutterkort2001optimized}, give up exactness at the ends and
minimize the width of each kernel's estimate instead, with breakpoints
chosen independently of the degree. Which estimates of a discrete Peano
kernel are best for a given purpose is the natural question in this setting;
we do not pursue it here.

\subsection*{Constraints}
The envelopes are linear in $Lb$ and in the positive and negative parts of
$\di b$. The conditions that the lower envelope of $b$ lies above a given
polygon, or that both envelopes lie between two polygons, become linear
constraints on the coefficients and on auxiliary variables for the
negative and positive parts of the
differences~\cite[Ch.~5]{lutterkort2000envelopes}. Splines above a polygon
or inside a polygonal channel can then be computed by linear or quadratic
programming~\cite{lutterkort1999smooth}. Refining the constraints
symbolically, by substituting the subdivision matrix, makes the optimal
values converge to that of the continuously constrained problem, and the
solutions too when that optimum is unique, as for the quadratic
cost~\cite[Sec.~5.3--5.4]{lutterkort2000envelopes}. Here it matters that the
bound is a pair of functions in $\spc{H}$ and not a number.

\section{Splines and the Green's function}
\label{sec:pea:limit}

For \Bsplines of degree $d \geq 2$, the discrete and the continuous
representations can be compared directly. Let the knot sequence have
$(d+1)$-fold end knots $\alpha$ and $\beta$ and interior knots of
multiplicity at most $d-1$, so that the splines are $C^1$ and the Greville
abscissae $\alpha = \grev{0} < \grev{1} < \dots < \grev{n} = \beta$
include the end points. Let $\di[i]b = \ve[i+1]{b'} - \ve[i]{b'}$, $0 < i
< n$, be the jump in slope of the control polygon $Lb$ at $\grev{i}$.
Since $Lb$ is piecewise linear, its second derivative on $(\alpha,\beta)$,
in the sense of distributions, is the measure
\begin{equation*}
  \mu_b = (Lb)'' = \sum_{0<i<n} \di[i]b \; \delta_{\grev{i}}.
\end{equation*}
The Green's function of $d^2/dx^2$ on $[\alpha,\beta]$ with zero boundary
values is
\begin{equation*}
  G(x,t) = -\frac{(\min(x,t)-\alpha)\,(\beta-\max(x,t))}{\beta-\alpha}.
\end{equation*}
For fixed $t$, $G(\cdot,t)$ vanishes at $\alpha$ and
$\beta$, is linear on both sides of $t$ and has a jump in slope of $1$ at
$t$. It differs from the fundamental solution $\frac{1}{2}\abs{\cdot-t}$
by an affine function. The function $Lb - \sum_i
\di[i]b\,G(\cdot,\grev{i})$ has second derivative $0$ on $(\alpha,\beta)$
and, because the end knots have multiplicity $d+1$, takes the values
$b(\alpha)$ and $b(\beta)$ at the ends. Hence
\begin{equation}
  \label{eq:pea:green:discrete}
  Lb(x) = \ell(x) + \sum_{0<i<n} \di[i]b \; G(x,\grev{i}),
\end{equation}
where $\ell$ is the linear interpolant of $b$ at $\alpha$ and $\beta$. The
control polygon is a superposition of Green's functions, centered at the
Greville abscissae and weighted by the differences. The continuous
counterpart is the Green's function representation
\begin{equation}
  \label{eq:pea:green}
  b(x) = \ell(x) + \int_\alpha^\beta G(x,t) \; b''(t)\,dt,
\end{equation}
with the same $\ell$, which holds because $b$ is $C^1$ and piecewise
polynomial, so that $b''(t)\,dt$ is its second derivative in the sense of
distributions. The Green's function is also the Peano kernel of the
example in Section~\ref{sec:pea:classic}: $G(\cdot,t)$ is the error of
linear interpolation at $\alpha$ and $\beta$, applied to
$\frac{1}{2}\abs{\cdot - t}$, and for $[\alpha,\beta] = [0,1]$, $G(c,t)$ is
the kernel $k(t)$ found there. Let $\ell_f$ be the linear interpolant of
$f$ at $\alpha$ and $\beta$. Comparing~\eqref{eq:pea:discrete} with that
example,
\begin{align*}
  (f-\ell_f)(c) &= \int_\alpha^\beta G(c,t) \; f''(t)\,dt
  && \text{(Peano)}, \\
  \lambda b(c) &= \sum_i \lambda\ad[i](c) \; \di[i]b
  && \text{(Proposition~\ref{prop:pea:bastrans})},
\end{align*}
with the error $\lambda b = b - Lb$ of the control polygon in the second
line. The discrete form replaces the linear interpolant by the control polygon, the measure
$f''(t)\,dt$ by $\mu_b$, and $G(\cdot,t)$ by $\lambda\ad[i] =
\ad[i] - L\ad[i]$, where $\ad[i]$ is the spline whose control polygon
is the fundamental solution $\frac{1}{2}\abs{\cdot - \grev{i}}$.

Let $Lb_k$ be the control polygon of $b$ after the $k$-th step of knot
insertion, with maximal knot spacing $h_k \to 0$. Then the discrete
representation~\eqref{eq:pea:green:discrete} converges to the continuous
one~\eqref{eq:pea:green}: the sum
in~\eqref{eq:pea:green:discrete} is $Lb_k - \ell$ and the integral
in~\eqref{eq:pea:green} is $b - \ell$, so the uniform convergence of one
to the other is the classical quadratic convergence of the control
polygon, $\norm{b - Lb_k}_\infty \leq C_d\,h_k^2\,\norm{b''}_\infty$ with
$b''$ the piecewise second derivative and $C_d$ depending only on
$d$~\cite{dahmen1986subdivision, prautzsch1994convergence},
\cite[Thm.~9.18]{lyche2026spline}. Since $Lb_k \to b$ uniformly, the
measures $\mu_k = (Lb_k)''$ converge to $b''(t)\,dt$ as distributions,
and since their total variation, the sum of the absolute jumps in slope of
$Lb_k$, does not increase under knot insertion, which forms convex
combinations of neighboring slopes~\cite{boehm1980inserting}, also weakly as measures.

\section{Outlook}
\label{sec:pea:outlook}

In two variables, the two readings of the univariate antidifferences
separate. In one variable, $d^2/dx^2$ is both the derivative in Peano's
theorem and the Laplacian, and the control polygon $\frac{1}{2}\abs{\cdot
- \grev{i}}$ of $\ad[i]$ is both a truncated power, up to a linear
function, and a fundamental solution (Section~\ref{sec:pea:limit}). Sard's
kernel theorems for functions of several
variables~\cite[Ch.~4, 7]{sard1963linear} extend the first reading: they
represent functionals by integrals of partial derivatives, mixed ones
among them. The second reading leads to the Laplacian and its Green's
functions.

The thesis uses difference operators of both
kinds~\cite[Ch.~4]{lutterkort2000envelopes}. In the interior of the
control net, they are discrete mixed derivatives for tensor-product
polynomials and a discrete Laplacian for B\'ezier triangles, and
univariate second differences on the boundary complete them.
Proposition~\ref{prop:pea:bastrans} covers both, since it asks only for a
right inverse $\ad$ and for $\ker\di \subseteq \ker\lambda$. In two
variables, neither condition is automatic, and both have to be checked for
each operator.

For a given simplification $L$, the difference operator $\di$ is a free
choice: different choices are different Peano factorizations of the same
error, and they change the bounds, not the error. Sard describes the search
for a suitable $\di$ for a given error~\cite[\S8:25]{sard1963linear}. For
control polygons, which choice of $\di$, and which estimates in
Theorem~\ref{thm:pea:rsbound} beyond the per-kernel optimum of the slefes,
give the best bounds for a given purpose is open.

\subsection*{A personal note}
When I wrote my dissertation, I suspected that splitting an approximation
error through a difference operator could not be new, but I did not know
of Sard's quotient theorem or of its use for Peano's kernel theorem, and my
search of the literature did not turn them up. It is satisfying to close
that gap after more than twenty-five years.

\subsection*{Use of AI tools}
This note was prepared with the help of Claude (Anthropic), an AI
assistant. Under the author's direction it restructured an earlier draft,
drafted and revised text and proofs, checked statements against the cited
literature and the author's thesis, and wrote the scripts that
produce the figures. The author reviewed all text,
proofs and references and takes full responsibility for the content.

\newpage
\bibliographystyle{plain}
\bibliography{peano}

\end{document}